\documentclass[a4paper,10pt]{article}
\usepackage[british]{babel}
\usepackage{amsmath,amssymb,amsthm}
\usepackage{xcolor}
\usepackage{microtype}
\usepackage[margin=1in]{geometry}
\usepackage[hidelinks,pdftitle={A Proof of the Flexible Atom Conjecture},pdfauthor={Paul Winkler}]{hyperref}
\usepackage{tikz}
\usepackage{orcidlink}
\usepackage{todonotes}

\newcommand{\emaillink}[2]{%
    \href{mailto:#1@#2}{%
        \tikz[x=1em,y=1em,line width=.06em,line cap=round,line join=round]{%
            \draw[rounded corners=.075em] (0,0) rectangle (.94,.60);
            \draw (.03,.55) -- (.47,.24) -- (.91,.55);
        }%
    }%
}

\newcommand{\bA}{\mathbf{A}}
\newcommand{\fB}{\mathfrak{B}}
\newcommand{\id}{\mathrm{Id}}
\newcommand{\deepindex}[1]{\raisebox{-0.25ex}{$\scriptscriptstyle #1$}}
\newtheorem*{thm}{Theorem}
\newtheorem*{claim}{Claim}
\begin{document}
\setlength{\abovedisplayskip}{5pt plus 2pt minus 3pt}
\setlength{\belowdisplayskip}{5pt plus 2pt minus 3pt}

\begin{center}
    {\Large\bfseries A Proof of the Flexible Atom Conjecture}\\[3pt]
    {\small Paul Winkler\footnote{This work is supported by ERC grant POCOCOP (No.~101071674). Funded by the European Union. Views and opinions expressed are however those of the author only and do not necessarily reflect those of the European Union or the European Research Council Executive Agency. Neither the European Union nor the granting authority can be held responsible for them.} \orcidlink{0009-0002-7080-4875}\enspace\emaillink{winkler.paul}{outlook.com}}\\[2pt]
    {\footnotesize Institute of Algebra, Dresden University of Technology, Germany}
\end{center}

\begin{abstract}
We prove Maddux's conjecture~\cite{Maddux1994} that every finite integral relation algebra with a flexible atom has a representation on a finite set. If the algebra has $n$ diversity atoms, we explicitly construct a square representation on a set of size $\mathcal O(n^{14})$. The proof is elementary and self-contained apart from standard facts about groups and relation algebras. We adapt a construction of finite $k$-existentially complete triangle-free graphs found by GPT-6.2 Sol and simplified by Carter~\cite{Carter}. ChatGPT~6.3 Astra found an initial proof, which the author subsequently revised. ChatGPT formalised the revised version of the proof in Lean~4; the code is available as an ancillary file on arXiv.
\end{abstract}

\noindent A relation algebra is called \emph{integral} if the identity $\id$ (the neutral element with respect to composition) is an atom. In an integral relation algebra the atoms other than $\id$ are called \emph{diversity atoms}. A diversity atom $f$ is called \emph{flexible} if $f\leq a\circ b$ for all diversity atoms $a,b$. A representation on a set $B$ is called \emph{square} if the Boolean top element of the algebra is interpreted as $B^2$.

\begin{thm}
Every finite integral relation algebra with a flexible atom has a square representation on a finite set.
\end{thm}

\begin{proof}
Let $\bA$ be a finite integral relation algebra with domain $A$, set of atoms $A_0$ and a flexible atom $f$. Set $P:=A_0\setminus\{\id\}$. A triple $(a,b,c)\in A_0^3$ is called \emph{allowed} if $c\leq a\circ b$, and \emph{forbidden} otherwise. We write $\breve{a}$ for the converse of $a$. By the cycle law~\cite[Theorem~294]{Maddux2006}, for all $a,b,c\in A_0$ we have
\begin{align*}
    c\leq a\circ b \quad\Longleftrightarrow\quad b\leq\breve{a}\circ c
    \quad\Longleftrightarrow\quad a\leq c\circ\breve{b}.
\end{align*}
Since $P$ is closed under converse, we have $f\leq\breve{b}\circ\breve{a}$ for all $a,b\in P$. Taking converses yields $\breve f\leq (\breve{b} \circ \breve{a})\breve{~} = a\circ b$, so $\breve f$ is flexible as well. By the cycle law, every triple in $P^3$ containing $f$ or $\breve f$ is therefore allowed.

We first construct a finite set $X$ together with a labelling $\lambda\colon X^2\to A_0$. We say that $z,x,y\in X$ \emph{realise} the triple $(\lambda(z,x),\lambda(x,y),\lambda(z,y))$. We will then construct a subset $B\subseteq X$ such that every triangle in $B$ realises an allowed triple and all witnesses required for composition can be found within $B$.

\smallskip
\noindent\emph{The set $X$ and its labelling.} Let $W:=\mathbb Z/29\mathbb Z$ be the field of order $29$ and set $D:=\{1,7,16,20,23,24,25\}\subseteq W$.\footnote{The digraph on $W$ where $(u,v)$ is an edge if and only if $u-v\in D$ is isomorphic via $u\mapsto -2u$ to the digraph on $29$ vertices constructed by Balister and Bollob\'as~\cite[Section~2]{BB}.} We claim that
\begin{align}
    D-D=W \qquad\text{and}\qquad 0\notin D\cup(D+D)\cup(D+D+D). \label{eq:D}
\end{align}
The set $D$ is the subgroup of $(W^\times,\cdot)$ generated by $7$. The set $1-D$ contains $0$ and representatives $7,14,5,10$ of the four cosets $D,2D,-D,-2D$ of $D$ in $W^\times$, respectively. Hence, $D-D=\bigcup_{d\in D}d(1-D)=W$. If $a+b=0$ or $a+b+c=0$ for some $a,b,c\in D$, then $-1=b/a\in D$ or $-1=a/c + b/c\in D+D$, respectively. However, $-1\not\in D$, and a direct computation shows that $-1\notin D+D$, a contradiction.

Set $I:=\{0,1,2\}\times\{0,\ldots,7\}$ and let $X$ be the set of all matrices $x=(x_{i,j})_{(i,j)\in I}$ with entries in $W\cup P\cup I$ satisfying the following conditions.
\begin{align*}
    &x_{0,0}\in W,\qquad x_{0,1}=(0,0),\qquad x_{0,j}\in I &&\text{for }j\in\{2,\ldots,7\},\\
    &x_{i,0}\in P,\qquad x_{i,1}\in W,\qquad x_{0,0}-x_{i,1}\in D &&\text{for }i\in\{1,2\},\\
    &(x_{1,1},\ldots,x_{1,7})\neq(x_{2,1},\ldots,x_{2,7}).
\end{align*}

For $x,y \in X$, each entry $x_{0,j}$ with $j\in\{1,\ldots,7\}$ is an element of $I$ and hence can be used as an index. In particular, $y_{x_{\deepindex{0,j}}}$ is well-defined. For $i\in\{1,2\}$, we define
\begin{align}
    x\to_i y\quad:\Longleftrightarrow\quad y_{x_{\deepindex{0,j}}}=x_{i,j}\quad\text{for all }j\in\{1,\ldots,7\}. \label{eq:arrow}
\end{align}
We write $x\to y$ if $x\to_i y$ for some $i\in\{1,2\}$. Note that $x\to_1 y$ and $x\to_2 y$ cannot both hold. Since $(x_{1,1},\ldots,x_{1,7})\neq(x_{2,1},\ldots,x_{2,7})$, we have $x_{1,j} \neq x_{2,j}$ for some $j \in \{1, \hdots, 7\}$. Thus, $y_{x_{\deepindex{0,j}}}$ cannot be equal to both $x_{1,j}$ and $x_{2,j}$.

If $x\to_i y$, then $y_{0,0}=y_{x_{\deepindex{0,1}}}=x_{i,1}$ by~\eqref{eq:arrow} with $j=1$, so $x_{0,0}-y_{0,0} = x_{0,0} - x_{i,1}\in D$. Thus, for all $x,y\in X$ we have
\begin{align}
    x\to y\quad\Longrightarrow\quad x_{0,0}-y_{0,0}\in D. \label{eq:diff}
\end{align}
Hence, if $x \to x$ for some $x \in X$, then $0 = x_{0,0} - x_{0,0} \in D$. If $x\to y\to x$, then
\begin{align}\label{eq:two-cycle}
    0 = (x_{0,0}-y_{0,0}) + (y_{0,0}-x_{0,0}) \in D+D.
\end{align}
Similarly, a directed cycle of length three would imply $0\in D+D+D$. But $0 \not\in D \cup (D+D) \cup (D+D+D)$ by~\eqref{eq:D}, so every directed cycle in $(X,\to)$ has length at least four.

Set $\lambda(x,x):=\id$ for every $x\in X$. If $x\to_i y$, set $\lambda(x,y):=x_{i,0}$ and $\lambda(y,x):=\breve{x_{i,0}}$. Fix a linear order~$<$ on~$X$. If $x<y$ and neither $x\to y$ nor $y\to x$, set $\lambda(x,y):=f$ and $\lambda(y,x):=\breve f$.

For a fixed $z\in X$, the map $x\mapsto\lambda(z,x)$ is constant on each of the two disjoint sets $\{x\in X\mid z\to_1 x\}$ and $\{x\in X\mid z\to_2 x\}$, with values $z_{1,0}$ and $z_{2,0}$, respectively.

\smallskip
\noindent\emph{The set $B$.} Suppose that some triangle $(z,x,y) \in X^3$ realises a forbidden triple $(\lambda(z,x),\lambda(x,y), \lambda(z,y))$. For any two distinct $u,v \in \{x,y,z\}$, we have $u\to v$ or $v\to u$, since otherwise $\lambda(u,v)\in\{f,\breve f\}$ by the definition of $\lambda$. As there is no directed cycle of length three, one vertex of the triangle has the other two vertices as out-neighbours; we can assume without loss of generality that $z \to x$ and $z \to y$, since, by the cycle law, every permutation of $(z,x,y)$ realises a forbidden triple. If $z\to_i x$ and $z\to_i y$ for the same $i$, then $x_{0,0}=z_{i,1}=y_{0,0}$, i.e., $x_{0,0} - y_{0,0} = 0 \not\in D$, so neither $x\to y$ nor $y\to x$ by~\eqref{eq:diff}, a contradiction. Interchanging $x$ and $y$ if necessary, we have $z\to_1 x$ and $z\to_2 y$, so $(z_{1,0},\lambda(x,y),z_{2,0})$ is forbidden.

Let $B$ be the set of all $z\in X$ such that for all $x,y\in X$ we have
\begin{align}
    z\to_1 x\ \text{ and }\ z\to_2 y
    \quad\Longrightarrow\quad (z_{1,0},\lambda(x,y),z_{2,0})\text{ is allowed}. \label{eq:B}
\end{align}
It follows that every triangle in $B$ realises an allowed triple.

For every $t\in W$, the matrix $z$ with first column $(t,f,f)^{\mathsf T}$ and all other columns equal to $((0,0),t-1,t-7)^{\mathsf T}$ belongs to $B$, since $z_{1,0} = z_{2,0} = f$ and thus $(z_{1,0}, \lambda(x,y), z_{2,0})$ is allowed for all $x,y \in X$. In particular, $|B|\geq 2$.

\begin{claim}[Witnesses for composition]
For all distinct $x,y\in X$ and all $a,b\in P$ such that $(a,\lambda(x,y),b)$ is allowed, there exists $z\in B$ with $\lambda(z,x)=a$ and $\lambda(z,y)=b$.
\end{claim}

Fix $x,y,a,b$ as in the claim. By the cycle law, $(b,\lambda(y,x),a)$ is allowed as well. Since $x_{0,0}-y_{0,0}$ and $y_{0,0}-x_{0,0}$ cannot both belong to $D$ by~\eqref{eq:two-cycle} and~\eqref{eq:D}, we can assume without loss of generality that
\begin{align*}
y_{0,0}-x_{0,0}\notin D,    
\end{align*}
interchanging $x,y$ and $a,b$ simultaneously if necessary.

By~\eqref{eq:D} we can choose $d,e\in D$ with $d-e=y_{0,0}-x_{0,0}$. Set $t:=x_{0,0}+d=y_{0,0}+e$. For $s_2,\ldots,s_7\in I$ to be specified below, define the matrix
\begin{align*}
    z:=\begin{pmatrix}
        t & (0,0) & s_2 & \cdots & s_7\\
        a & x_{0,0} & x_{s_{\deepindex{2}}} & \cdots & x_{s_{\deepindex{7}}}\\
        b & y_{0,0} & y_{s_{\deepindex{2}}} & \cdots & y_{s_{\deepindex{7}}}
    \end{pmatrix}.
\end{align*}
Since $t-x_{0,0},t-y_{0,0}\in D$, we have $z\in X$ if and only if the two lower rows of $z$ differ in some column $j\in\{1,\ldots,7\}$. If $z\in X$, then $z\to_1 x$ and $z\to_2 y$ by construction, so $\lambda(z,x)=a$ and $\lambda(z,y)=b$.

The remaining difficulty is to show that $z \in B$; condition~\eqref{eq:B} requires $(a,\lambda(x',y'),b)$ to be allowed for \emph{every} pair $x',y'\in X$ with $z\to_1 x'$ and $z\to_2 y'$. Since $(a,\lambda(x,y),b)$, $(a,f,b)$ and $(a,\breve f,b)$ are allowed, it suffices to choose $s_2,\ldots,s_7$ so that $z\in X$ and for all $x',y'\in X$ we have
\begin{align}
    z\to_1 x'\ \text{ and }\ z\to_2 y'
    \quad\Longrightarrow\quad \lambda(x',y')\in\{\lambda(x,y),f,\breve f\}. \label{eq:atoms}
\end{align}

If $z\in X$, then for all $x',y'\in X$ with $z\to_1 x'$ and $z\to_2 y'$ we have $x'\neq y'$ and, by~\eqref{eq:arrow},
\begin{align}\label{eq:xequalsxprime}
x'_r=x_r \quad\text{and}\quad y'_r=y_r\qquad \text{for every } r\in\{(0,0),s_2,\ldots,s_7\}.    
\end{align}
In particular, $y'_{0,0}-x'_{0,0}=y_{0,0}-x_{0,0}\notin D$, so $y'\not\to x'$ by~\eqref{eq:diff}. We distinguish three cases.

\smallskip
\noindent\emph{Case 1.} Suppose that $x_{0,0}-y_{0,0}\notin D$. Since $x\neq y$, we can choose $r\in I$ with $x_r\neq y_r$ and set
\begin{align*}
    \begin{pmatrix} s_2 & s_3 & s_4 & s_5 & s_6 & s_7 \end{pmatrix} := \begin{pmatrix} r & (0,0) & (0,0) & (0,0) & (0,0) & (0,0) \end{pmatrix}.
\end{align*}
The two lower rows of $z$ differ in column~$2$ since $z_{1,2} = x_{s_{\deepindex{2}}} = x_r \neq y_r = y_{s_{\deepindex{2}}} = z_{2,2}$, so $z\in X$. Since $x'_{0,0}-y'_{0,0}=x_{0,0}-y_{0,0}\notin D$, we also have $x'\not\to y'$ by~\eqref{eq:diff}. Hence $\lambda(x',y')\in\{f,\breve f\}$ by the definition of $\lambda$.

It remains to consider the case where $x_{0,0}-y_{0,0}\in D$. Since $0\notin D$, this implies $z_{1,1}=x_{0,0}\neq y_{0,0}=z_{2,1}$. Thus, the two lower rows of $z$ differ in column~$1$, so $z\in X$ regardless of the choice of $s_2,\ldots,s_7\in I$.

Following Carter's argument~\cite[Claim~4 in the proof of Theorem~2.7]{Carter}, we choose $s_2,\ldots,s_7$ so that for all $x',y'\in X$ with $z\to_1 x'$ and $z\to_2 y'$ we have
\begin{align*}
    x\not\to_i y\quad\Longrightarrow\quad x'\not\to_i y'\qquad\text{for }i\in\{1,2\}.
\end{align*}
By~\eqref{eq:arrow}, for each $i\in\{1,2\}$ with $x\not\to_i y$ we can choose $j_i\in\{1,\ldots,7\}$ with $y_{x_{\deepindex{0,j_i}}}\neq x_{i,j_i}$. Again by~\eqref{eq:arrow}, it suffices to show that $y'_{x'_{\deepindex{0,j_i}}}\neq x'_{i,j_i}$.

\smallskip
\noindent\emph{Case 2.} Suppose that $x\not\to y$. Set
\begin{align*}
    \begin{pmatrix} s_2 & s_3 & s_4 & s_5 & s_6 & s_7 \end{pmatrix} := \begin{pmatrix} (0,j_1) & (1,j_1) & x_{0,j_1} & (0,j_2) & (2,j_2) & x_{0,j_2} \end{pmatrix}.
\end{align*}
Let $i\in\{1,2\}$ and set $j:=j_i$. Since $(0,j),(i,j),x_{0,j}\in\{s_2,\ldots,s_7\}$, we have
\begin{alignat*}{2}
    y'_{x'_{\deepindex{0,j}}}
    &= y'_{x_{\deepindex{0,j}}} &\qquad& \text{since $x'_{0,j}=x_{0,j}$ by~\eqref{eq:xequalsxprime} applied to } r=(0,j)\\
    &= y_{x_{\deepindex{0,j}}}  &\qquad& \text{by~\eqref{eq:xequalsxprime} applied to } r=x_{0,j}\\
    &\neq x_{i,j}               &\qquad& \text{by the choice of } j_i\\
    &= x'_{i,j}                 &\qquad& \text{by~\eqref{eq:xequalsxprime} applied to } r=(i,j).
\end{alignat*}
Thus $x'\not\to_i y'$ for both $i\in\{1,2\}$ by~\eqref{eq:arrow}. Since $y'\not\to x'$, we have $\lambda(x',y')\in\{f,\breve f\}$ by the definition of $\lambda$.

\smallskip
\noindent\emph{Case 3.} Suppose that $x\to_i y$ for some $i\in\{1,2\}$. Set $h:=3-i$, then $x\not\to_h y$, since $x\to_1 y$ and $x\to_2 y$ cannot both hold. Set
\begin{align*}
    \begin{pmatrix} s_2 & s_3 & s_4 & s_5 & s_6 & s_7 \end{pmatrix} := \begin{pmatrix} (i,0) & (0,0) & (0,0) & (0,j_h) & (h,j_h) & x_{0,j_h} \end{pmatrix}.
\end{align*}
Since $(0,j_h),(h,j_h),x_{0,j_h}\in\{s_2,\ldots,s_7\}$, the same argument as in Case 2 gives $x'\not\to_h y'$. If also $x'\not\to_i y'$, then $\lambda(x',y')\in\{f,\breve f\}$ since $y'\not\to x'$. If, however, $x'\to_i y'$, then $s_2=(i,0)$ gives
\begin{align*}
    \lambda(x',y')=x'_{i,0}=x'_{s_{\deepindex{2}}} \stackrel{(\ref{eq:xequalsxprime})}{=} x_{s_{\deepindex{2}}} = x_{i,0}=\lambda(x,y).
\end{align*}

In all three cases, $z\in X$ and~\eqref{eq:atoms} holds. Since $a=z_{1,0}$ and $b=z_{2,0}$, this implies $z\in B$ by~\eqref{eq:B}. This proves the claim.

\smallskip
\noindent\emph{The representation.} Let $\fB$ be the structure with domain $B$ and a binary relation $u^\fB:=\{(x,y)\in B^2\mid\lambda(x,y)\leq u\}$ for each $u\in A$. Since distinct atoms are incomparable, for all $a\in A_0$ and $x,y\in B$ we have
\begin{align*}
    (x,y)\in a^\fB\quad\Longleftrightarrow\quad\lambda(x,y)\leq a\quad\Longleftrightarrow\quad\lambda(x,y)=a.
\end{align*}
By the definition of $\lambda$, $u\mapsto u^\fB$ preserves the Boolean operations and converse, and $\id^\fB = \{(x,x) \mid x \in B\}$.

Let $x\in B$ and $a\in P$. Choose $y\in B\setminus\{x\}$. Since $(a,\lambda(x,y),f)$ is allowed, the claim gives $z\in B$ with $\lambda(z,x)=a$ and $\lambda(z,y)=f$. Hence, $(z,x)\in a^\fB$, so $a^\fB\neq\varnothing$; since also $\id^\fB \neq \varnothing$, we get $a^\fB\neq\varnothing$ for every atom $a$, which implies that $u\mapsto u^\fB$ is injective.

For $u,v\in A$, it follows from distributivity in $\bA$ that $u\circ v$ is the join of all $a\circ b$ with $a,b\in A_0$, $a\leq u$ and $b\leq v$. Since $u\mapsto u^\fB$ preserves finite joins and $\id^\fB$ is equality on $B$, it suffices to show that
\begin{align*}
    (a\circ b)^\fB=a^\fB\circ b^\fB \qquad\text{for all }a,b\in P.
\end{align*}

Let $a,b\in P$ and $x,y\in B$. Suppose that $(x,y)\in a^\fB\circ b^\fB$. Then there exists $z\in B$ with $\lambda(x,z)=a$ and $\lambda(z,y)=b$. If $x\neq y$, then $x,z,y$ are pairwise distinct since $a,b\in P$. Hence, $x,z,y$ realise the allowed triple $(a,b,\lambda(x,y))$, i.e., $\lambda(x,y)\leq a\circ b$. If $x=y$, then $b=\breve{a}$ and hence $\lambda(x,y)=\id\leq a\circ b$ by the cycle law. In both cases, $(x,y)\in(a\circ b)^\fB$.

Conversely, suppose that $(x,y)\in(a\circ b)^\fB$. Then $\lambda(x,y)\leq a\circ b$, so $b\leq\breve{a}\circ\lambda(x,y)$ by the cycle law. If $x=y$, then $b=\breve{a}$ and, as in the proof of injectivity, we can choose $z\in B$ with $\lambda(z,x)=b$. If $x\neq y$, the claim applied to $x,y$ and $\breve{a},b$ gives $z\in B$ with $\lambda(z,x)=\breve{a}$ and $\lambda(z,y)=b$. In both cases $(x,z)\in a^\fB$ and $(z,y)\in b^\fB$, so $(x,y)\in a^\fB\circ b^\fB$. Thus, $\fB$ is a finite square representation of $\bA$.
\end{proof}

Since $|I|=24$, we have
\begin{align*}
    |B|\leq |X|&\leq |W|\cdot |I|^6\cdot |P|^2\cdot |D|^2\cdot |P\cup W\cup I|^{12}\\
    &\leq 29\cdot 24^6\cdot |P|^2\cdot 7^2\cdot (|P|+53)^{12}=\mathcal O(|P|^{14}).
\end{align*}

\begingroup
\small
\renewcommand{\refname}
\endgroup

\end{document}